\documentclass[11pt]{amsart}

\usepackage[a4paper,margin=30mm]{geometry}
\usepackage[T1]{fontenc}
\usepackage[utf8]{inputenc}
\usepackage{lmodern}
\usepackage{amsmath,amssymb,amsthm,mathtools}
\usepackage{booktabs,array,tabularx}
\usepackage{enumitem}
\usepackage{microtype}
\usepackage{xcolor}
\usepackage{listings}
\usepackage[colorlinks=true,linkcolor=blue!50!black,citecolor=blue!50!black,urlcolor=blue!50!black]{hyperref}

\newtheorem{theorem}{Theorem}[section]
\newtheorem{corollary}[theorem]{Corollary}
\newtheorem{lemma}[theorem]{Lemma}
\newtheorem{proposition}[theorem]{Proposition}

\newcommand{\C}{\mathbb{C}}
\newcommand{\R}{\mathbb{R}}
\newcommand{\Z}{\mathbb{Z}}
\newcommand{\Tcal}{\mathcal{T}}
\newcommand{\Acal}{\mathcal{A}}
\newcommand{\one}{\mathbf{1}}
\newcommand{\Gbar}{\bar{G}}
\newcommand{\Ebar}{\bar{E}}
\newcommand{\Elow}{\underline{E}}
\newcommand{\off}{\mathrm{off}}

\lstdefinelanguage{lean}{
  morekeywords={def,theorem,lemma,Prop,Type,fun,by,have,show,let,in,where},
  sensitive=true,
  morecomment=[l]{--},
  morecomment=[s]{/-}{-/},
  morestring=[b]",
}
\title{Any 12 points can be covered by disjoint unit disks}

\author{Pierre Perrault\\
\tiny{\lowercase{pierre.perrault@outlook.com}}}

\subjclass[2020]{Primary 52C15; Secondary 05C35, 68V20}
\keywords{Covering by unit disks, honeycomb packing, hexagonal lattice, Tur\'an's theorem}

\begin{document}

\begin{abstract}
We prove that any twelve points in the plane can be covered by closed unit disks with pairwise disjoint interiors; more precisely, some rotation and translation of the honeycomb packing of unit disks covers them. The proof averages over rotations of the packing. A loss identity for the holes of the packing and a first-order bound reduce the theorem to three inequalities on the circular averages of two pairwise functions, a shortfall and an excess. These inequalities are established with a radial majorant, a uniform X-ray-type estimate, an edge function for nearly touching copies and a corner-area bound for very close points, and a four-point lemma with Tur\'an's theorem for twelve vertices completes the argument.
\end{abstract}

\maketitle

% =================================================================== 1
\section{Introduction}\label{sec:intro}

Following \cite{CKR}, let $\sigma_2$ be the largest integer $n$ such that every set of $n$ points in the plane can be covered by unit disks with pairwise disjoint interiors. We prove that $\sigma_2 \ge 12$: any twelve points are covered by a suitable rotation and translation of the honeycomb packing of unit disks. The precise statement is given in the following Theorem~\ref{thm:main}.

\begin{theorem}\label{thm:main}
Let $\Lambda = \{2m + n(1+i\sqrt3) : m, n \in \Z\}$ be the lattice of centers of the honeycomb packing.
For any twelve points $p_1, \dots, p_{12}$ of the plane $\C$ there exist an angle $\alpha$ and a vector $c$ such that every $p_k$ lies within distance $1$ of the set $c + e^{i\alpha}\Lambda$.
\end{theorem}

\subsection{Background}

The question goes back to a puzzle of Naoki Inaba \cite{inaba}: \emph{any ten points in the plane can be covered
by non-overlapping unit disks}. Inaba's solution is probabilistic: translate the hexagonal packing of unit disks by a
uniformly random vector. A given point is covered with probability $\pi/\sqrt{12}\approx0.9069>9/10$, so the expected
number of uncovered points among ten is less than one, and some translate of the packing covers all ten points. Winkler popularised the puzzle \cite{winkler} and suggested in the solutions that the argument could extend to eleven or twelve points, without proof. Aloupis, Hearn, Iwasawa and Uehara \cite{ahiu} made the same claim for twelve points. Their argument proves the result for eleven points, but fails for twelve due to an incorrect numerical inequality. Point sets that are not coverable have been given with $55$ points \cite{elser},
$53$ points \cite{okayama}, $50$ and $45$ points \cite{ahiu}, and recently $44$ points \cite{nakai,kps}.

\subsection{Outline of the proof}

A translate $c + \Lambda$ covers a point $p$ exactly when $c$ avoids the \emph{hole} of $p$, the set of points at distance more than $1$ from $p + \Lambda$. In the torus $\C/\Lambda$, of area $2\sqrt3$, each hole has area $2\sqrt3 - \pi \approx 0.3225$.

The density argument works as long as $n$ holes are too small in total to cover the torus, that is, while $n(2\sqrt3 - \pi) < 2\sqrt3$. This holds exactly for $n \le 10$ (this is Inaba's argument in the language of holes). Twelve holes have total area about $3.870$ against a torus of area about $3.464$, so if they cover the torus they must overlap by at least $0.406$ in total. The proof shows that, on average over rotations, twelve holes cannot overlap this much while still covering the torus. More precisely, suppose that no rigid motion of the packing covers $p_1, \dots, p_{12}$. Then for every angle $\alpha$ the holes of the rotated points $e^{i\alpha}p_k$ cover the torus. The proof derives a contradiction in three steps.

\begin{enumerate}
\item \textbf{Accounting (Sections~\ref{sec:loss} and~\ref{sec:first}).} When twelve holes cover the torus, a loss identity measures their total overlap exactly: the losses $L_k$ satisfy $\sum L_k = 12c_{12}$, where $c_{12} = (2\sqrt3 - \pi) - \sqrt3/6 \approx 0.0338$. A polar formula writes each loss as an integral over directions. Comparing it with a fixed price $\varpi$ gives a lower bound for $L_k$ in terms of two pairwise functions of the difference vectors, a shortfall $K$ and an excess $E$.
\item \textbf{Averaging (Section~\ref{sec:avg}).} Integrating over $\alpha$ replaces $K$ and $E$ by their circular averages $A(r)$ and $\Ebar(r)$, which depend only on distances. With $B = (P_0 - c_{12})/11 \approx 40.70 \times 10^{-4}$, where $P_0 \approx 0.0786$ is the total price, three facts finish the proof: (a) $A(r) \le 0.83B$ for $r \in [0.25, 1.96] \cup [2.04, \infty)$; (b) $A(r) \le 1.06B$ for $r \in [1.96, 2.04]$; (c) $11(A(r) - 0.83B) \le \Ebar(r_0)$ whenever $0 < r_0 \le r < 0.25$. A four-point lemma and Tur\'an's theorem for twelve vertices combine them into a contradiction.
\item \textbf{Estimates (Sections~\ref{sec:copies} to~\ref{sec:factc}).} The three facts come from the analysis of a single point and its lattice copies: a radial majorant, an X-ray inequality, an edge function for copies near distance $2$, and a corner-area bound for the excess of very close points. 
\end{enumerate}

% =================================================================== 2
\section{Setting}\label{sec:setting}

\subsection{The lattice and the torus distance}\label{ssec:lattice}

The lattice $\Lambda = \{2m + n(1+i\sqrt3) : m, n \in \Z\}$ satisfies $|2m + n(1+i\sqrt3)|^2 = 4(m^2 + mn + n^2)$. Distinct lattice points are at distance at least $2$, and unit disks centred on $\Lambda$ have disjoint interiors: this is the honeycomb packing.

For $x, y \in \C$ let $d(x, y) = \min_{\lambda \in \Lambda} |x - y - \lambda|$, the distance in the torus $\C/\Lambda$; the minimum is attained. A point $p$ lies in one of the closed unit disks centred on $c + \Lambda$ if and only if $d(p, c) \le 1$.

\subsection{The hexagon}

The Voronoi cell $V$ of the origin, made of the points at least as close to $0$ as to any other lattice point, is a regular hexagon with inradius $1$, circumradius $2/\sqrt3$ and area $2\sqrt3$. Let $\varphi(\theta) \in [0, \pi/6]$ be the distance from $\theta$ to the nearest multiple of $\pi/3$, the \emph{fold angle}. Then $r e^{i\theta} \in V$ if and only if $0 \le r \le h(\theta)$, where $h(\theta) = \sec\varphi(\theta)$.

Every Voronoi cell $q + V$ is a fundamental domain of $\Lambda$, and on $V$ the torus distance to the origin is the Euclidean norm. Integrals of functions of the fold angle reduce to one twelfth of the circle, $\int_0^{2\pi} f(\varphi(\theta))\,d\theta = 12\int_0^{\pi/6} f$. In particular
\begin{equation}\label{eq:hex}
\int_0^{2\pi}\int_0^{h(\theta)}r dr d\theta = \int_0^{2\pi} \tfrac12\, h(\theta)^2 \, d\theta = 2\sqrt3.
\end{equation}

\subsection{Holes}

The \emph{hole} of a point $p$ is the $\Lambda$-periodic set $O_p = \{y : d(y, p) > 1\}$. By Section~\ref{ssec:lattice}, the translate $c + \Lambda$ covers a finite set of points $p_k$ if and only if $c$ lies in none of the holes $O_{p_k}$.

\begin{lemma}[area of a hole]\label{lem:hole}
For every $p \in \C$, $|V \cap O_p| = 2\sqrt3 - \pi$.
\end{lemma}

\begin{proof}
Changing the fundamental domain from $V$ to $p + V$ reduces the claim to $p = 0$. There $V \cap O_0 = \{r e^{i\theta} : 1 < r \le h(\theta)\}$, whose area is $\int_0^{2\pi} \frac12\big(h(\theta)^2 - 1\big)\,d\theta  = 2\sqrt3 - \pi$.
\end{proof}

\subsection{Rigid covers}

Points $p_1, \dots, p_n$ admit a \emph{rigid cover} if there are $\alpha \in \R$ and $c \in \C$ such that each $p_k$ lies within distance $1$ of $c + e^{i\alpha}\Lambda$.

\begin{lemma}\label{lem:rigid}
If $p_1, \dots, p_n$ admit no rigid cover, then for every angle $\alpha$ the holes of the rotated points $e^{i\alpha}p_1, \dots, e^{i\alpha}p_n$ cover $\C$: for every $c$ there is a $k$ with $d(e^{i\alpha}p_k, c) > 1$.
\end{lemma}

\begin{proof}
If $d(e^{i\alpha}p_k, c) \le 1$ for all $k$, rotating by $-\alpha$ shows that every $p_k$ lies within distance $1$ of $e^{-i\alpha}c + e^{-i\alpha}\Lambda$, a rigid cover.
\end{proof}

% =================================================================== 3
\section{The loss identity}\label{sec:loss}

In Sections~\ref{sec:loss} and~\ref{sec:first}, $q_1, \dots, q_{12}$ are points that are pairwise non-congruent modulo $\Lambda$ and whose holes cover the torus: for every $c \in \C$ some $k$ has $d(q_k, c) > 1$. We write $O_k$ for the hole of $q_k$.

\subsection{Farthest-point cells}

The \emph{farthest-point cell} of $q_k$ is the set $C_k$ of points $y$ with $d(y, q_k) > d(y, q_j)$ for every $j \ne k$. The cells are $\Lambda$-periodic and pairwise disjoint. For non-congruent points $a$ and $b$, the tie set $\{y : d(y, a) = d(y, b)\}$ lies in a countable union of perpendicular bisectors and is therefore null. Hence the cells cover $V$ up to a null set, and $\sum_k |V \cap C_k| = |V| = 2\sqrt3$.

\begin{lemma}\label{lem:cell}
$C_k \subseteq O_k$ for every $k$.
\end{lemma}

\begin{proof}
Let $y \in C_k$. Because the holes cover the torus, $d(q_j, y) > 1$ for some $j$. Either $j = k$, or $d(y, q_k) > d(y, q_j) > 1$.
\end{proof}

\subsection{The identity}

The \emph{loss} of $q_k$ is $L_k = |V \cap (O_k \setminus C_k)|$, the area of the part of its hole, measured in a fundamental domain, where $q_k$ is not the farthest point.

\begin{proposition}[loss identity]\label{prop:loss}
$\sum_k L_k = 12(2\sqrt3 - \pi) - 2\sqrt3 = 12c_{12}$, where $c_{12} = (2\sqrt3 - \pi) - \sqrt3/6 \approx 0.033834$.
\end{proposition}

\begin{proof}
By Lemma~\ref{lem:cell} and Lemma~\ref{lem:hole}, $L_k = |V \cap O_k| - |V \cap C_k| = (2\sqrt3 - \pi) - |V \cap C_k|$. Summing over $k$ and using $\sum_k |V \cap C_k| = 2\sqrt3$ gives the claim.
\end{proof}

\subsection{The polar formula}

For $v \notin \Lambda$ let $W_v = \{y : |y| < |y - c| \text{ for every } c \in v + \Lambda\}$, the set of points closer to the origin than to any point of $v + \Lambda$. It is an intersection of open half-planes containing the origin, hence star-shaped about it. Its radial function is
\begin{equation}\label{eq:rho}
\rho_v(\theta) = \inf \Big\{ \frac{|c|^2}{2\,\operatorname{Re}(e^{-i\theta}c)} : c \in v + \Lambda,\ \operatorname{Re}(e^{-i\theta}c) > 0 \Big\} \in (0, \infty],
\end{equation}
in the sense that $r e^{i\theta} \in W_v$ if and only if $r < \rho_v(\theta)$.
Let $\Phi(\theta, r) = \frac12\big(\min(r, h(\theta))^2 - 1\big)_+$ be the \emph{loss density}, and let $R_k(\theta)$ be the maximum of $\rho_{q_j - q_k}(\theta)$ over $j \ne k$.

\begin{proposition}[polar formula]\label{prop:polar}
$L_k = \int_0^{2\pi} \Phi\big(\theta, R_k(\theta)\big)\,d\theta$.
\end{proposition}

\begin{proof}
Move the fundamental domain to $q_k + V$ and translate by $-q_k$. For $y \in V$ the torus distance to the origin is $|y|$, so $y$ lies outside the cell of the origin exactly when $|y| \le d(y, q_j - q_k)$ for some $j \ne k$. Up to ties, which are null, this means $y \in W_{q_j - q_k}$ for some $j \ne k$. The translated set is therefore, up to a null set, $\{r e^{i\theta} : 1 < r \le h(\theta),\ r < R_k(\theta)\}$, whose area in polar coordinates is the stated integral.
\end{proof}

\begin{lemma}\label{lem:Rk}
$R_k(\theta) > 1$ for every $\theta$.
\end{lemma}

\begin{proof}
The point $q_k + e^{i\theta}$ is covered by some hole: $d(q_j, q_k + e^{i\theta}) > 1$ for some $j$. Since $e^{i\theta} \in V$, its torus distance to the origin is $1$, so $j \ne k$. Then $|e^{i\theta}| = 1 < d(e^{i\theta}, q_j - q_k)$, that is, $e^{i\theta} \in W_{q_j - q_k}$, and $\rho_{q_j - q_k}(\theta) > 1$.
\end{proof}

% =================================================================== 4
\section{The first-order bound}\label{sec:first}

\subsection{The price}

Fix the cap $c = 0.0162$ and define the \emph{price} of a direction by $\varpi(\theta) = \min\big(c, \frac12\tan^2\varphi(\theta)\big)$. The two terms agree when $\tan\varphi = \sqrt{2c} = 0.18$, that is, at $\varphi_c = \arctan 0.18 \approx 0.178093$. The total price is
\begin{equation}\label{eq:P0}
P_0 = \int_0^{2\pi} \varpi(\theta) \, d\theta = 6\,(0.18 - \varphi_c) + 12\,c\,\Big(\frac{\pi}{6} - \varphi_c\Big) \approx 0.078609 .
\end{equation}
The price never exceeds $\frac12\tan^2\varphi(\theta) = \Phi(\theta, h(\theta))$, the largest possible loss density in direction $\theta$. We also set $T = 1 + 2c = 1.0324$ and $t_c = \sqrt T \approx 1.016071$; then $\Phi(\theta, r) \ge \varpi(\theta)$ as soon as $r \ge t_c$.

\subsection{Shortfall and excess}

For $x \in \C$ define the \emph{shortfall} $K(x)$ and the \emph{excess} $E(x)$ by
\begin{align}
K(x) &= \int_{\{\theta \,:\, \rho_x(\theta) > 1\}} \big( \varpi(\theta) - \Phi(\theta, \rho_x(\theta)) \big)_+ \, d\theta, \label{eq:K}\\
E(x) &= \int_0^{2\pi} \big( \Phi(\theta, \rho_x(\theta)) - \varpi(\theta) \big)_+ \, d\theta . \label{eq:E}
\end{align}
The shortfall measures how far the copies $x + \Lambda$ fall short of the price in the directions where they reach beyond the unit circle; the excess measures how far their loss density exceeds the price. The map $(x, \theta) \mapsto \rho_x(\theta)$ is an infimum of countably many measurable functions, so $K$ and $E$ are Borel measurable. They satisfy $0 \le K \le P_0$ and $0 \le E \le 2\sqrt3 - \pi$.

\begin{proposition}[first-order bound]\label{prop:first}
For every $k$ and every $i \ne k$,
\[
L_k \ \ge\ P_0 - \sum_{j \ne k} K(q_j - q_k) + E(q_i - q_k) .
\]
\end{proposition}

\begin{proof}
Fix $\theta$ and let $R = R_k(\theta)$, attained at some $j_0 \ne k$. Pointwise,
\[
\Phi(\theta, R) = \varpi(\theta) - \big(\varpi(\theta) - \Phi(\theta, R)\big)_+ + \big(\Phi(\theta, R) - \varpi(\theta)\big)_+ .
\]
Since $R > 1$ by Lemma~\ref{lem:Rk}, the middle term is the integrand of $K(q_{j_0} - q_k)$ at $\theta$, hence at most the sum of the integrands over all $j \ne k$. Since $\Phi$ is nondecreasing in $r$ and $\rho_{q_i - q_k}(\theta) \le R$, the last term dominates the integrand of $E(q_i - q_k)$. Integrating over $\theta$ and applying Proposition~\ref{prop:polar} gives the bound.
\end{proof}

\begin{corollary}\label{cor:first}
For every choice of indices $i(k) \ne k$,
\[
12\,P_0 - \sum_{k} \sum_{j \ne k} K(q_j - q_k) + \sum_{k} E(q_{i(k)} - q_k) \ \le\ 12\,c_{12} .
\]
\end{corollary}

\begin{proof}
Sum Proposition~\ref{prop:first} over $k$ and apply the loss identity.
\end{proof}

% =================================================================== 5
\section{Averaging over rotations: the criterion}\label{sec:avg}

\subsection{Circular averages}

For a bounded measurable function $f$ on $\C$ and $r \ge 0$, let $\bar f(r) = \frac{1}{2\pi}\int_0^{2\pi} f(r e^{i\alpha}) d\alpha$ be its average over the circle of radius $r$. A change of variable gives $\int_0^{2\pi} f(e^{i\alpha}d)\,d\alpha = 2\pi \bar f(|d|)$ for every $d \in \C$. We write $A(r)=\bar K(r)$ for the average shortfall and $\Ebar(r)$ for the average excess.

\subsection{The averaged inequality}

Let $p_1, \dots, p_{12}$ be distinct. An angle $\alpha$ is \emph{exceptional} if $e^{i\alpha}p_j \equiv e^{i\alpha}p_k$ modulo $\Lambda$ for some $j \ne k$. For each pair $(j, k)$ and each $\lambda \in \Lambda$, at most countably many $\alpha$ satisfy $e^{i\alpha}(p_j - p_k) = \lambda$, so the exceptional angles form a countable, hence null, set.

\begin{proposition}[averaged inequality]\label{prop:avg}
If twelve distinct points $p_1, \dots, p_{12}$ admit no rigid cover, then for every choice of indices $i(k) \ne k$,
\[
12\,P_0 - \sum_{k} \sum_{j \ne k} A(|p_j - p_k|) + \sum_{k} \Ebar(|p_{i(k)} - p_k|) \ \le\ 12\,c_{12} .
\]
\end{proposition}

\begin{proof}
For a non-exceptional $\alpha$ the rotated points $q_k = e^{i\alpha}p_k$ are pairwise non-congruent, and their holes cover the torus by Lemma~\ref{lem:rigid}. Corollary~\ref{cor:first} applies to them, with differences $q_j - q_k = e^{i\alpha}(p_j - p_k)$. Integrate over $\alpha \in [0, 2\pi]$, which is legitimate because $K$ and $E$ are bounded and measurable, and use rotation invariance.
\end{proof}

\subsection{Three facts}

Let $B = (P_0 - c_{12})/11 \approx 40.704 \times 10^{-4}$, $B_1 = 0.83B \approx 33.785 \times 10^{-4}$ and $B_2 = 1.06B \approx 43.147 \times 10^{-4}$. Call $[1.96, 2.04]$ the \emph{window}.

\begin{itemize}
\item \textbf{Fact (a)} (Section~\ref{sec:facta}). $A(r) \le B_1$ for every $r \in [0.25, 1.96] \cup [2.04, \infty)$.
\item \textbf{Fact (b)} (Section~\ref{sec:factb}). $A(r) \le B_2$ for every $r$ in the window.
\item \textbf{Fact (c)} (Section~\ref{sec:factc}). $11(A(r) - B_1) \le \Ebar(r_0)$ whenever $0 < r_0 \le r < 0.25$.
\end{itemize}

Fact (b) allows the average shortfall to exceed $B$, but only in the window, where pairs are rare by the next two lemmas. Fact (c) lets very close pairs exceed $B_1$ provided the excess of the nearest neighbour pays for it.

\subsection{Pairs in the window}

\begin{lemma}[four points]\label{lem:four}
No four points of the plane have all six mutual distances in the window.
\end{lemma}

\begin{proof}
After a rigid motion the points are $0$, $t$, $c$ and $d$ with $t \in [1.96, 2.04]$. Each of $c$ and $d$ is at window distance from both $0$ and $t$, which forces its abscissa into $[0.898, 1.102]$ and the square of its ordinate into $[2.627, 3.3552]$. Expanding $(y_c^2 - 2.627)(y_d^2 - 2.627) \ge 0$ gives $|y_c y_d| \ge 2.626$. If $y_c y_d > 0$ then $|c - d|^2 \le 0.204^2 + 2 \cdot 3.3552 - 2 \cdot 2.626 < 1.96^2$; if $y_c y_d < 0$ then $|c - d|^2 \ge 2 \cdot 2.627 + 2 \cdot 2.626 > 2.04^2$.
\end{proof}

\begin{lemma}[Tur\'an~\cite{turan}]\label{lem:turan}
A graph on twelve vertices with no complete subgraph on four vertices has at most $48$ edges, the number of edges of the Tur\'an graph $K_{4,4,4}$.
\end{lemma}

By the two lemmas, at most $48$ unordered pairs, that is at most $96$ of the $132$ ordered pairs $(j, k)$, have $|p_j - p_k|$ in the window.

\subsection{The contradiction}

\begin{proposition}[criterion]\label{prop:criterion}
Facts \textup{(a)}, \textup{(b)} and \textup{(c)} contradict Proposition~\ref{prop:avg}. Consequently Theorem~\ref{thm:main} holds.
\end{proposition}

\begin{proof}
Choose $i(k)$ to be a nearest neighbour of $p_k$ and put $r_0(k) = |p_{i(k)} - p_k|$. Fix an ordered pair $(j, k)$ with $r = |p_j - p_k|$. If $r$ is in the window, $A(r) \le B_2$ by fact (b). If $r \ge 0.25$ and $r$ is outside the window, $A(r) \le B_1$ by fact (a). If $r < 0.25$, then $A(r) \le B_1 + (A(r) - B_1)_+$, and since $r \ge r_0(k)$ and $\Ebar \ge 0$, fact (c) gives $(A(r) - B_1)_+ \le \Ebar(r_0(k))/11$.

Each $k$ has at most eleven close partners. Using $B_1 \le B_2$ and the bound of $96$ window pairs,
\[
\sum_{k} \sum_{j \ne k} A(|p_j - p_k|) \ \le\ 96\,B_2 + 36\,B_1 + \sum_{k} \Ebar(r_0(k)) \ =\ 131.64\,B + \sum_{k} \Ebar(r_0(k)) .
\]
Because $B > 0$ and $131.64B < 132B = 12(P_0 - c_{12})$, the left side of Proposition~\ref{prop:avg} exceeds $12c_{12}$, a contradiction.
\end{proof}

The proof of Theorem~\ref{thm:main} is thus reduced to the three facts. The coefficients $0.83$ and $1.06$ are parameters, chosen so that $96 \cdot 1.06 + 36 \cdot 0.83 < 132$; the remaining sections establish the facts for these values.

% =================================================================== 6
\section{One point and its copies}\label{sec:copies}

This section gathers the estimates for $A$ and $\Ebar$ used in Sections~\ref{sec:facta} to~\ref{sec:factc}. Recall $T = 1.0324$ and $t_c = \sqrt T \approx 1.0160709$, and put $R = 2t_c \approx 2.0321417$.

\subsection{Copies}

For $w \ne 0$ and $\operatorname{Re}(e^{-i\theta}w) > 0$ let $\sigma_\theta(w) = |w|^2/(2\operatorname{Re}(e^{-i\theta}w))$, $\sigma_\theta(w) = \infty$ otherwise. The single-copy integrand, the single-copy shortfall and its circular average are
\begin{gather*}
J(w, \theta) = \one[\sigma_\theta(w) > 1] \, \big( \varpi(\theta) - \Phi(\theta, \sigma_\theta(w)) \big)_+, \\
G(w) = \int_0^{2\pi} J(w, \theta)\, d\theta, \qquad \Gbar(r, \lambda) = \frac{1}{2\pi} \int_0^{2\pi} G(r e^{i\alpha} + \lambda)\, d\alpha .
\end{gather*}

\begin{lemma}[copies]\label{lem:copies}
$K(x) \le \sum_\lambda G(x + \lambda)$, the sum running over any finite set of lattice points containing those with $|x + \lambda| < R$. Consequently $A(r) \le \sum_\lambda \Gbar(r, \lambda)$, summed over the lattice points with $|\lambda| < r + R$.
\end{lemma}

\begin{proof}
If $\rho_x(\theta) \ge t_c$ the integrand of $K$ vanishes at $\theta$. Otherwise $\rho_x(\theta) = \sigma_\theta(x + \lambda)$ for some $\lambda$, and $|x + \lambda|/2 \le \sigma_\theta(x + \lambda) < t_c$ forces $|x + \lambda| < R$; the integrand of $K$ then equals $J(x + \lambda, \theta)$.
\end{proof}

\subsection{The radial majorant}\label{ssec:radial}

For $s \ge 1$ and $a \ge 0$ put
\begin{equation}\label{eq:gA}
g_A(s, a) = s^2 \Big( \arccos\frac{a}{s} - \arccos a \Big) - a \Big( \sqrt{s^2 - a^2} - \sqrt{1 - a^2} \Big),
\end{equation}
with the conventions $\arccos x = 0$ for $x \ge 1$ and $\sqrt x = 0$ for $x \le 0$, and let $g(\rho) = g_A(t_c, \rho/2)$.

\begin{lemma}[radial majorant]\label{lem:radial}
\textup{(i)} $G(w) \le g(|w|)$ for every $w$. \textup{(ii)} $g_A(s, \cdot)$ is nondecreasing on $[0, 1]$, nonincreasing on $[1, s]$ and zero on $[s, \infty)$. Hence $g$ increases on $[0, 2]$, decreases on $[2, \infty)$, vanishes on $[R, \infty)$ and attains its maximum $g(2) \approx 38.63 \times 10^{-4}$.
\end{lemma}

\begin{proof}
Since $\varpi \le c$ and $\Phi(\theta, \sigma) \ge \frac12(\sigma^2 - 1)$ for $\sigma \le h(\theta)$, one has $J(w, \theta) \le \frac12\big(T - \sigma_\theta(w)^2\big)_+ \, \one[\sigma_\theta(w) > 1]$. Integrating this bound in polar coordinates centred on the direction of $w$ gives $g(|w|)$. Part (ii) follows from the sign of the derivative, whose numerator on $(0, 1)$ is $p(p - q)^2$ with $p = \sqrt{s^2 - a^2}$ and $q = \sqrt{1 - a^2}$.
\end{proof}

 With $a = \rho/2$, $p = \sqrt{T - a^2}$ and $q = \sqrt{1 - a^2}$, one has $p - q = 2c/(p + q)$ and, for $0 < \rho < 2$,
\begin{equation}\label{eq:gnum}
g(\rho) = T \arctan \frac{a\,(p - q)}{a^2 + p q} - a\,(p - q) .
\end{equation}

\subsection{The X-ray inequality and shells}

\begin{lemma}[X-ray inequality]\label{lem:xray}
For every $d \ge 0$, $\int_0^\infty g\big(\sqrt{d^2 + v^2}\big)\,dv \le 2\pi\kappa$, where $\kappa = (T t_c - 1)/3 - c \approx 1.3052 \times 10^{-4}$.
\end{lemma}

\begin{proof}
We have $g(\rho) = \iint u\, f_t(\rho)\,dt\,du$ over $1 < t \le u \le t_c$, with $f_t(\rho) = \rho\big/\big(t\sqrt{t^2 - \rho^2/4}\big)$. For each $t$, $\int_0^\infty f_t\big(\sqrt{d^2 + v^2}\big)\,dv \le 2\pi$, by comparison with $4/\sqrt{b^2 - v^2}$ where $b^2 = 4t^2 - d^2$. By Tonelli the integral is at most $\int_1^{t_c} 2\pi u(u - 1)\,du = 2\pi\kappa$.
\end{proof}

\begin{corollary}[shells]\label{cor:shells}
If $r > 0$, $\lambda \ne 0$ and $r + |\lambda| > R$, then, letting $\Tcal(r, |\lambda|) = \frac{4\kappa}{\sqrt{(r + |\lambda|)^2 - R^2}}$, we have
\(
\Gbar(r, \lambda) \ \le\ \Tcal(r, |\lambda|) .
\)
Moreover $\Gbar(r, \lambda) = 0$ when $|\lambda| \ge r + R$ or $|\lambda| \le r - R$, and $\Gbar(r, 0) \le g(r)$.
\end{corollary}

\begin{proof}
By Lemma~\ref{lem:radial}, $\Gbar(r, \lambda)\le \frac{1}{2\pi} \int_0^{2\pi} g(|r e^{i\alpha} + \lambda|)\, d\alpha$.
After a rotation so that $\lambda$ is a negative real number, $|r e^{i\alpha} + \lambda|^2 = d^2 + v^2$ with $d = \big|r - |\lambda|\big|$ and $v = 2\sqrt{r|\lambda|}\,\sin(\alpha/2)$. This substitution unfolds the circle onto a line at distance $d$. Wherever $g$ does not vanish, the Jacobian is at least $\sqrt{(r + |\lambda|)^2 - R^2}/2$, and Lemma~\ref{lem:xray} applies.
\end{proof}

\subsection{The self term}

\begin{lemma}[self term]\label{lem:self}
Let $a_0(r) = \Gbar(r, 0)$. For every $r \ge 0$,
\[
a_0(r) \ \le\ \frac{6}{\pi} \Big( 0.18\,\varphi_c - \log T + \Big( \frac{\pi}{6} - \varphi_c \Big) \big( T \varphi_c - 0.18 \big) \Big) \ \le\ 28.749 \times 10^{-4} .
\]
\end{lemma}

Riemann sums with nodes $\arctan t$ for $t = 0.0893$, $0.1117$, $0.1343$, $0.1571$ and $0.18$ refine this to $a_0(r) \le 27.009 \times 10^{-4}$ for $r \ge 2.002$, $a_0(r) \le 22.628 \times 10^{-4}$ for $r \ge 2.005$ and $a_0(r) \le 16.263 \times 10^{-4}$ for $r \ge 2.01$.

\begin{proof}
Using the price at $\theta$ itself instead of the cap, $J(w, \theta) \le \frac12\big(t_{\varpi(\theta)}^2 - \sigma_\theta(w)^2\big)_+ \, \one[\sigma_\theta(w) > 1]$ with $t_v = \sqrt{1 + 2v}$. Fubini gives $a_0(r) \le \frac{1}{2\pi}\int g_A\big(t_{\varpi(\theta)}, r/2\big)\,d\theta$, which the twelve-fold symmetry reduces to $[0, \pi/6]$. Since $g_A(s, a) \le g_A(s, 1)$, the worst radius is $r = 2$, and the identities $\int_0^{\varphi_c} (\varphi\sec^2\varphi - \tan\varphi)\,d\varphi = 0.18\,\varphi_c - \log T$ and $g_A(t_c, 1) = T\varphi_c - 0.18$ give the closed form.
\end{proof}

\subsection{The edge function}\label{ssec:edge}

Copies at distance close to $2$ dominate in the window. We write such a copy as $w = 2a\,e^{i(k\pi/3 + \varepsilon)}$, with $a$ close to $1$ and a small angle $\varepsilon$ to a lattice direction. Let $\mu(\psi)^2 = \min(T, \sec^2\psi)$ and define the \emph{edge function}
\begin{equation}\label{eq:S}
S(a, \varepsilon) = \int_{-\pi}^{\pi} \tfrac12 \big( \mu(\psi)^2 - a^2 \sec^2(\psi - \varepsilon) \big)_+ \, \one\big[ a \sec(\psi - \varepsilon) > 1 \big] \, d\psi .
\end{equation}

\begin{lemma}[edge function]\label{lem:edge}
For $a \ge 0.95$ and $|\varepsilon| \le 0.3$, $G(2a\,e^{i(k\pi/3 + \varepsilon)}) \le S(a, \varepsilon)$. Moreover:
\begin{enumerate}[label=\textup{(\arabic*)},ref=\arabic*]
\item\label{edge:zero} $S(a, \varepsilon) = 0$ if $|\varepsilon| \le 0.17$ and $\cos|\varepsilon| + 0.18\sin|\varepsilon| \le a$;
\item\label{edge:mono} $S(a, \varepsilon) \le S(1, \varepsilon)$ for $a \ge 1$, and $S(1, \varepsilon) \le S(1, e)$ for $|\varepsilon| \le e \le 0.3$;
\item\label{edge:one} $S(1, e) = Te/2 - \tan(e/2) \le ce$ for $0 \le e \le 0.1$;
\item\label{edge:inner} $S(a, \varepsilon) \le S(1, \varepsilon) + \eta(a)$ for $0.95 \le a < 1$, where $\eta(a) = (1 - a^2)\big(\sqrt{T - a^2} - \sqrt{1 - a^2}\big)/a$;
\item\label{edge:radial} $S(a, \varepsilon) \le g(2a)$;
\item\label{edge:closed} if $1 \le a_1 \le a$, $0 < e \le 0.3$, $|\varepsilon| \le e$, $a_1 \le \cos e + 0.18\sin e$ and $e - \varphi_c \le \beta_1 = \arccos(a_1/t_c)$, then
\[
S(a, \varepsilon) \le \frac12\Big(0.18 + \frac{\cos e\,(1 + a_1^2) - 2a_1}{\sin e} + T(e + \beta_1 - \varphi_c) - a_1\sqrt{T - a_1^2}\Big).
\]
\end{enumerate}
\end{lemma}

\begin{proof}[Proof sketch]
The first claim compares $J$ with the integrand of $S$, using $\varpi(\psi) \le \frac12\big(\mu(\psi)^2 - 1\big)$ and $\mu(\psi)^2 \le h(\psi)^2$ near the lattice directions. Item~\ref{edge:zero} rests on the identity $t_c\cos(\varphi_c - e) = \cos e + 0.18\sin e$. Items~\ref{edge:one} and~\ref{edge:closed} are explicit integrations, split at $\varphi_c$ and at the angles where the two terms of the integrand cross; item~\ref{edge:inner} integrates the extra term $\frac12(1 - a^2)\sec^2\varphi$ over $a/t_c < \cos\varphi < a$.
\end{proof}

\subsection{The far field}

\begin{lemma}[far field]\label{lem:far}
For $r \ge 4$, with $w = 2/\sqrt3$,
\[
A(r) \ \le\ \frac{4\pi\kappa}{\sqrt3} \Big( w \sqrt{1 - R/r} + I(r) \Big), \qquad I(r) = \int_{-R}^{R} \frac{u + r + w}{\sqrt{(2r + u)^2 - R^2}} \, du .
\]
\end{lemma}

The function $I$ is nonincreasing on $[4, \infty)$, and $I(r) = F(2r + R) - F(2r - R)$ with $F(t) = \sqrt{t^2 - R^2} + (w - r)\log\big(t + \sqrt{t^2 - R^2}\big)$.

\begin{proof}
By Lemma~\ref{lem:copies} and Corollary~\ref{cor:shells}, the copy $\lambda$ contributes at most $\tau_r(|\lambda|)$, equal to $\Tcal(r, |\lambda|)$ for $r - R < |\lambda| < r + R$ and to $0$ otherwise. Spread each contribution over the Voronoi cell $\lambda + V$, of area $2\sqrt3$ and circumradius $w$, against the nonincreasing majorant $\tau^*_r(s) = \Tcal\big(r, \max(s - w, r - R)\big)$ supported on $r - R - w < s < r + R + w$. Then $2\sqrt3 \sum_\lambda \tau_r(|\lambda|) \le \int_\C \tau^*_r(|x|)\,dx = 2\pi\int_0^\infty s\,\tau^*_r(s)\,ds$, and the last integral is computed in closed form.
\end{proof}

% =================================================================== 7
\section{Fact (a): pairs outside the window}\label{sec:facta}

\begin{proposition}\label{prop:facta}
$A(r) \le B_1 \approx 33.785 \times 10^{-4}$ for every $r \in [0.25, 1.96] \cup [2.04, \infty)$.
\end{proposition}

The proof splits the range at $r = 4$. Below $4$ only six lattice shells can contribute, and each is bounded by the shell bound; beyond $4$ the far-field lemma applies. All entries in Tables~\ref{tab:near} and~\ref{tab:far} are certified upper bounds, and the margin is the relative gap to $B_1$.

\subsection{The range \texorpdfstring{$[0.25, 4]$}{[0.25, 4]}}

If $r + R \le 6.3$, Lemma~\ref{lem:copies} involves only the origin and the shells of radii $m = 2, 2\sqrt3, 4, 2\sqrt7$ and $6$, which contain $N_m = 6, 6, 6, 12$ and $6$ points. For $r \in [r_1, r_2]$, Corollary~\ref{cor:shells} and the monotonicity of $g$ on $[0, 2]$ give
\[
A(r) \ \le\ g(r_2) + \sum_{m \,<\, r_2 + R} N_m \, \Tcal(r_1, m),
\]
where the term $g(r_2)$ is dropped when $r_1 \ge R$, because then $\Gbar(r, 0) = 0$. Shells with $m \ge r_2 + R$ contribute nothing.

\begin{table}[htbp]
\caption{Certified bounds for $A(r)$ on $[0.25, 4]$.}\label{tab:near}
\centering
\begin{tabular}{@{}llrr@{}}
\toprule
Interval of $r$ & Shells used (radius $m$) & Bound for $A(r)$, $\times 10^{-4}$ & Margin to $B_1$ \\
\midrule
$[0.25, 0.30]$ & $2$ & $32.8235$ & $2.8\%$ \\
$[0.30, 0.50]$ & $2$ & $29.7459$ & $12.0\%$ \\
$[0.50, 1.43]$ & $2$ & $24.1389$ & $28.5\%$ \\
$[1.43, 1.96]$ & $2, 2\sqrt3$ & $29.8068$ & $11.8\%$ \\
$[2.04, 3.25]$ & $2, 2\sqrt3, 4$ & $20.6023$ & $39.0\%$ \\
$[3.25, 3.96]$ & $2, 2\sqrt3, 4, 2\sqrt7$ & $23.4188$ & $30.7\%$ \\
$[3.96, 4.00]$ & $2, 2\sqrt3, 4, 2\sqrt7, 6$ & $24.2019$ & $28.4\%$ \\
\bottomrule
\end{tabular}
\end{table}

The first rows have a self term $g(r_2)$ between $0.39 \times 10^{-4}$ and $11.44 \times 10^{-4}$. The tightest row, $r \in [0.25, 0.30]$, is dominated by $6\Tcal(0.25, 2) \le 32.432 \times 10^{-4}$ from the six nearest copies.

\subsection{The range \texorpdfstring{$[4, \infty)$}{[4, infinity)}}

For $r \ge 4$ we use Lemma~\ref{lem:far}. Since $I$ is nonincreasing, on an interval $[r_1, r_2]$ it suffices to bound $I(r_1)$ and $\sqrt{1 - R/r_2}$. The certified values are $I(4) \le 2.678423075$, $I(4.5) \le 2.596469106$, $I(5.5) \le 2.483768561$ and $I(8) \le 2.335082864$, obtained from the closed form for $I$ with the logarithmic lower bound $\log y \ge 2(z + z^3/3 + z^5/5 + z^7/7)$, $z = (y - 1)/(y + 1)$. On $[8, \infty)$ we use $\sqrt{1 - R/r} \le 1$.

\begin{table}[htbp]
\caption{Certified far-field bounds for $A(r)$.}\label{tab:far}
\centering
\begin{tabular}{@{}lrr@{}}
\toprule
Interval of $r$ & Bound for $A(r)$, $\times 10^{-4}$ & Margin to $B_1$ \\
\midrule
$[4, 4.5]$ & $33.4607$ & $1.0\%$ \\
$[4.5, 5.5]$ & $33.2697$ & $1.5\%$ \\
$[5.5, 8]$ & $32.9641$ & $2.4\%$ \\
$[8, \infty)$ & $33.0464$ & $2.2\%$ \\
\bottomrule
\end{tabular}
\end{table}

The far field is the tightest part of fact (a). Since $I(r) \to R$, the bound decreases towards $(4\pi\kappa/\sqrt3)(w + R) \approx 30.18 \times 10^{-4}$ as $r \to \infty$, but near $r = 4$ the margin is only $1.0\%$; this is where the choice $B_1 = 0.83B$ is most constrained.

% =================================================================== 8
\section{Fact (b): the window}\label{sec:factb}

\begin{proposition}\label{prop:factb}
$A(r) \le B_2 \approx 43.147 \times 10^{-4}$ for every $r \in [1.96, 2.04]$.
\end{proposition}

For $r$ in the window, $r + R < 2\sqrt7$, so only the origin and the shells of radii $2$, $2\sqrt3$ and $4$ contribute:
\[
A(r) \ \le\ a_0(r) + 6\,\Gbar(r, \lambda_2) + 6\,\Gbar(r, \lambda_{2\sqrt3}) + 6\,\Gbar(r, \lambda_4),
\]
where $\lambda_m$ stands for any lattice vector of norm $m$; each bound below holds for all six vectors of its shell. Corollary~\ref{cor:shells} is too weak here: at $r = 1.96$ the shell bounds and Lemma~\ref{lem:self} add up to $49.78 \times 10^{-4}$. Copies $r e^{i\alpha} + \lambda$ whose norm is close to $2$ must be handled with the edge function.

\subsection{Step majorants on a circle}

Fix a shell vector $\lambda = m\,e^{i\theta_\lambda}$ and a subinterval of the window. As $\alpha$ varies, the copy $r e^{i\alpha} + \lambda$ has norm $\rho(\alpha) = |r e^{i\alpha} + \lambda|$. We bound $G(r e^{i\alpha} + \lambda)$ by a step function of $\rho$ with nodes $n_1 < \dots < n_N$, cell by cell:
\begin{itemize}
\item \textbf{Radial cells}, $\rho \le 1.99$: $G \le g(n_i)$ on $(n_{i-1}, n_i]$, by Lemma~\ref{lem:radial}.
\item \textbf{Edge cells}, $1.99 \le \rho \le 2.0322$: the copy points within a certified angle $e$ of a lattice direction (Lemma~\ref{lem:dir}), so $G \le S(\rho/2, \varepsilon)$ with $|\varepsilon| \le e$. This is bounded by item~\ref{edge:inner} of Lemma~\ref{lem:edge} when $\rho < 2$, and by item~\ref{edge:closed} or item~\ref{edge:zero} when $\rho \ge 2$.
\item \textbf{Far cell}, $\rho > 2.0322 > R$: $G = 0$.
\end{itemize}

\begin{lemma}[direction of a copy]\label{lem:dir}
Let $w = r e^{i\alpha} + m\,e^{i\theta_\lambda}$ with $|w| = \rho > 0$, and suppose $\theta_\lambda + \off$ and $\theta_\lambda - \off$ are multiples of $\pi/3$. If $(m^2 + \rho^2 - r^2)/(2m\rho)$, the cosine of the angle between $w$ and $\lambda$, lies in $[\cos(\off + e), \cos(\off - e)]$, then $w = \rho\,e^{i(k\pi/3 + \varepsilon)}$ for some integer $k$ and some $|\varepsilon| \le e$. When $\off \le e$ the upper condition is not needed.
\end{lemma}

The offset is $\off = \pi/3$, $\pi/6$ and $0$ for the shells of radius $2$, $2\sqrt3$ and $4$, the angles of the triangles with sides $(2, 2, 2)$, $(2, 2, 2\sqrt3)$ and $(2, 2, 4)$ at the vertex $-\lambda$.

\begin{lemma}[arcs and Abel summation]\label{lem:abel}
For $|\lambda| = m > 0$ and $r, n > 0$, the set of $\alpha \in [0, 2\pi)$ with $|r e^{i\alpha} + \lambda| \le n$ has measure $2\arccos\big((r^2 + m^2 - n^2)/(2rm)\big)$. Hence, if $G(r e^{i\alpha} + \lambda) \le b_i$ whenever $n_{i-1} < \rho(\alpha) \le n_i$, and $G = 0$ beyond $n_N$,
\[
\Gbar(r, \lambda) \ \le\ \frac{1}{2\pi} \sum_{i=1}^{N} (b_i - b_{i+1}) \cdot 2 \arccos \frac{r^2 + m^2 - n_i^2}{2 r m}, \qquad b_{N+1} = 0 .
\]
\end{lemma}

Each $\arccos$ is bounded from above or from below, according to the sign of $b_i - b_{i+1}$, uniformly over the $r$-interval. This uses rational bounds on the ratio $(r^2 + m^2 - n^2)/(2rm)$ and Taylor bounds for $\cos$ near multiples of $\pi/6$.

\begin{table}[htbp]
\caption{Edge cells for the shell of radius $2$ ($r \in [1.96, 2.04]$).}\label{tab:edge}
\centering
\begin{tabular}{@{}llll@{}}
\toprule
Range of $\rho$ & Angle $e$ & Bound used (Lemma~\ref{lem:edge}) & Bound for $G$, $\times 10^{-4}$ \\
\midrule
$[1.990, 1.996]$ & $0.0262$ & $S(1, e) + \eta(a_1)$, item~\ref{edge:inner} & $18.5365$ \\
$[1.996, 2.000]$ & $0.0245$ & $S(1, e) + \eta(a_1)$, item~\ref{edge:inner} & $11.6016$ \\
$[2.000, 2.005]$ & $0.0245$ & closed form, item~\ref{edge:closed} & $3.9736$ \\
$[2.005, 2.012]$ & $0.0265$ & closed form, item~\ref{edge:closed} & $0.8226$ \\
$[2.012, 2.0322]$ & $0.0322$ & $S = 0$, item~\ref{edge:zero} & $0$ \\
\bottomrule
\end{tabular}
\end{table}

The step majorant for this shell has 21 nodes, from $0.5$ to $2.0322$, and gives $\Gbar(r, \lambda_2) \le 1.06595 \times 10^{-4}$. The shell of radius $2\sqrt3$ uses 16 nodes and gives $\Gbar(r, \lambda_{2\sqrt3}) \le 1.00768 \times 10^{-4}$. For the shell of radius $4$ the window is split into four subintervals, each with 8 nodes.

\subsection{Assembly}

The margins in Table~\ref{tab:window} are measured against the certified lower bound $B_2 \ge 43.146 \times 10^{-4}$. The first cell is the tightest estimate of fact (b), with a margin of about $1.1\%$ of $B_2$; in the whole proof only the far field near $r = 4$ (Table~\ref{tab:far}) is tighter. In that cell the self term $a_0(r)$ contributes two thirds of the total.

\begin{table}[htbp]
\caption{Certified bounds for $A(r)$ in the window (all entries $\times 10^{-4}$).}\label{tab:window}
\centering
\small
\setlength{\tabcolsep}{4.5pt}
\begin{tabular}{@{}lrrrrrr@{}}
\toprule
Interval of $r$ & $a_0(r)$ & $6\Gbar(r, \lambda_2)$ & $6\Gbar(r, \lambda_{2\sqrt3})$ & $6\Gbar(r, \lambda_4)$ & Bound for $A(r)$ & Margin to $B_2$ \\
\midrule
$[1.960, 2.002]$ & $28.7489$ & $6.3957$ & $6.0461$ & $1.4695$ & $42.6601$ & $0.4859$ \\
$[2.002, 2.005]$ & $27.0083$ & $6.3957$ & $6.0461$ & $2.6480$ & $42.0980$ & $1.0480$ \\
$[2.005, 2.010]$ & $22.6270$ & $6.3957$ & $6.0461$ & $5.2990$ & $40.3679$ & $2.7781$ \\
$[2.010, 2.040]$ & $16.2623$ & $6.3957$ & $6.0461$ & $11.3915$ & $40.0956$ & $3.0504$ \\
\bottomrule
\end{tabular}
\end{table}

% =================================================================== 9
\section{Fact (c): very close pairs}\label{sec:factc}

\begin{proposition}\label{prop:factc}
$11(A(r) - B_1) \le \Ebar(r_0)$ whenever $0 < r_0 \le r < 0.25$.
\end{proposition}

For very close pairs the average shortfall can exceed $B_1$, by up to a factor two. The proof shows that the excess of the nearest neighbour pays for it: we bound $A$ from above and $\Ebar$ from below on $(0, 0.25)$ and compare the two in Table~\ref{tab:credit}.

\subsection{Upper bounds for \texorpdfstring{$A$}{A}}

\begin{lemma}[shortfall of a close point]\label{lem:close}
If $|y| \le 0.09$, then $K(y) \le Q_L = g(0.09) + 0.0472c + 3\sigma_L = 66.26274 \times 10^{-4}$, where $\sigma_L = 19.5 \times 10^{-4}$. Consequently $A(r) \le Q_L$ for $0 \le r \le 0.09$.
\end{lemma}

\begin{proof}
Only the copies $y$ and $y + 2e^{ij\pi/3}$ for $j = 0, \dots, 5$ lie within distance $R$, and $G(y) \le g(0.09) \le 0.11634 \times 10^{-4}$. Writing $q_j = 1 + (y/2)\,e^{-ij\pi/3}$, we have $y + 2e^{ij\pi/3} = 2|q_j|\,e^{i(j\pi/3 + \arg q_j)}$ with $0.955 \le |q_j| \le 1.045$ and $|\arg q_j| \le 0.0472$. Let $k$ be the lattice direction nearest to $\arg y$. The copy with $j = k$ and one of the copies with $j = k \pm 1$ lie on the side of $y$, and their edge functions vanish by item~\ref{edge:zero} of Lemma~\ref{lem:edge}.

The other copy with $j = k \pm 1$ points outward, $|q_j| \ge 1$, so its shortfall is at most $S(1, 0.0472) \le 0.0472c$ by items~\ref{edge:mono} and~\ref{edge:one}. Each of the three remaining copies has shortfall at most $\sigma_L$: by $S(1, \varepsilon) \le 0.0472c$ if $|q_j| \ge 1$, by $g(2|q_j|) \le g(1.99) \le 18.88 \times 10^{-4}$ if $|q_j| \le 0.995$, and by $S(1, \varepsilon) + \eta(|q_j|) \le 19.33 \times 10^{-4}$ in between.
\end{proof}

This bound is not sharp, but it suffices. For $r \in [0.09, 0.25]$ only the six vectors of norm $2$ matter, and Corollary~\ref{cor:shells} gives $A(r) \le g(r_2) + 6\Tcal(r_1, 2)$ on $[r_1, r_2]$. Chaining these bounds gives the upper bounds $U$ of Table~\ref{tab:credit}, each valid for all $r \in [r_0, 0.25)$ with $r_0$ in its row.

\subsection{Lower bounds for \texorpdfstring{$\Ebar$}{E}}

Let $x = r e^{i\alpha}$ with $r \le 0.25$. Where $s \le h(\theta)$ and $s \le \rho_x(\theta)$, the excess integrand satisfies $\big(\Phi(\theta, \rho_x(\theta)) - \varpi(\theta)\big)_+ \ge \frac12(s^2 - T)_+$. So the excess of $x$ is at least the area, outside the disk of radius $t_c$, of any part of the hexagon that lies in $W_x$. Such parts are found near the vertices of $V$ on the far side of $x$.

Let $\theta_k = \pi/6 + k\pi/3$ be a vertex direction and $\psi = \theta_k - \alpha$, and suppose $\cos\psi \le -0.3412$, that is $|\psi| \ge 110^\circ$. Consider the corner region $R' = \{s\,e^{i(\theta_k + \varphi)} : |\varphi| \le \pi/6,\ t_c < s \le \rho'(\varphi)\}$, where $\rho'(\varphi) = \min\big((1 - \sigma_1)/\cos(\varphi + \pi/6),\ (1 - \sigma_2)/\cos(\varphi - \pi/6)\big)$ describes the corner of $V$ with its two edges moved inwards by $\sigma_1$ and $\sigma_2$.

\begin{lemma}[corner region]\label{lem:corner}
If $0 \le \sigma_j \le 0.1777$ and $\sigma_j \ge (\kappa_j)_+\, r/(2 - r)$, where $\kappa_1 = -\cos(\psi - \pi/6) - \tau\sin(\psi - \pi/6)$ and $\kappa_2 = -\cos(\psi + \pi/6) + \tau\sin(\psi + \pi/6)$ for $\tau = 0.18$ and $\tau = 0.68$, then $R' \subseteq W_x$. Consequently the excess of $x$ over the directions $[k\pi/3, (k + 1)\pi/3]$ is at least
\[
\Acal(h_1, h_2; a_1, a_2) = \frac{4 h_1 h_2 - h_1^2 - h_2^2}{2\sqrt3} - \frac{h_1^2 \tan a_1 + h_2^2 \tan a_2}{2} + \frac{T\,(a_1 + a_2 - \pi/3)}{2},
\]
with $h_j = 1 - \sigma_j$, for any $a_1, a_2 \in [0, 1]$ with $\tan a_1 \le (2h_2 - h_1)/(\sqrt3\,h_1)$ and $\tan a_2 \le (2h_1 - h_2)/(\sqrt3\,h_2)$.
\end{lemma}

\begin{proof}[Proof sketch]
One checks $\rho'(\varphi) \le \rho_x(\theta_k + \varphi)$ copy by copy: for the copy $x$ itself because $\cos(\psi + \varphi) \le 0$; for the two copies $x + 2e^{ij\pi/3}$ across the two edges of the corner by the shift conditions, which are affine in $\tau$ and so need only be checked at its endpoints; for the four other neighbours and the far copies by crude bounds. For $a_j = \arccos(h_j/t_c)$, $\Acal$ is exactly the area of $R'$; smaller $a_j$ give a lower bound.
\end{proof}

We now average over $\alpha$ and the six vertices. The range $|\psi| \in [110^\circ, 180^\circ]$ is cut into five arcs. On each arc rational bounds $K_1 \ge \kappa_1$ and $K_2 \ge \kappa_2$ are certified, and for each radius $\rho$ of a grid the shifts $\sigma = K_+\rho/(2 - \rho)$, the angles $a_j$ and an area $A_i$ are chosen. Since the first arc has length $\pi/18$ and the others $\pi/12$, this gives
\[
\Ebar(r) \ \ge\ \frac{A_1}{3} + \frac{A_2 + A_3 + A_4 + A_5}{2} \qquad (0 < r \le \rho).
\]

\begin{table}[htbp]
\caption{Arc certificates, and the areas used at $\rho = 0.09$.}\label{tab:arcs}
\centering
\begin{tabular}{@{}lrrr@{}}
\toprule
Arc ($\pm\psi$) & Bound $K_1$ for $\kappa_1$ & Bound $K_2$ for $\kappa_2$ & Area $A_i$ at $\rho = 0.09$, $\times 10^{-4}$ \\
\midrule
$[110^\circ, 120^\circ]$ & $-0.179999$ & $1.209298$ & $234.4324$ \\
$[120^\circ, 135^\circ]$ & $0.084953$ & $1.206026$ & $221.8891$ \\
$[135^\circ, 150^\circ]$ & $0.344116$ & $1.141923$ & $193.1453$ \\
$[150^\circ, 165^\circ]$ & $0.579828$ & $1.000001$ & $179.2733$ \\
$[165^\circ, 180^\circ]$ & $0.776026$ & $0.919339$ & $165.8685$ \\
\bottomrule
\end{tabular}
\end{table}

The same certificates, with the radius-dependent shifts, give the lower bounds $\Elow(\rho)$ of Table~\ref{tab:credit} for $\rho = 0.09$, $0.11$, $0.13$, $0.16$, $0.20$ and $0.25$. At $\rho = 0.25$ the shifted corners on the last arc no longer reach beyond $t_c$, and that area is taken to be $0$.

\subsection{The credit table}

The column $11(U - B_1)$ of Table~\ref{tab:credit} uses the certified lower bound $B_1 \ge 33.784 \times 10^{-4}$. In every row it is below $\Elow$, which proves Proposition~\ref{prop:factc}. Because $U$ decreases with $r_0$ while each row covers all $r \ge r_0$, a single comparison per row suffices.

\begin{table}[htbp]
\caption{Upper bounds $U$ for $A(r)$ on $[r_0, 0.25)$ and lower bounds $\Elow$ for $\Ebar(r_0)$ (all entries $\times 10^{-4}$).}\label{tab:credit}
\centering
\begin{tabular}{@{}lrrrl@{}}
\toprule
Range of $r_0$ & $U$ & $11(U - B_1)$ & $\Elow$ & Source of $U$ \\
\midrule
$(0, 0.09]$ & $66.2627$ & $357.27$ & $458.232$ & Lemma~\ref{lem:close} \\
$(0.09, 0.11]$ & $64.2844$ & $335.50$ & $376.689$ & $g(0.11) + 6\Tcal(0.09, 2)$ \\
$(0.11, 0.13]$ & $55.3281$ & $236.98$ & $303.951$ & $g(0.13) + 6\Tcal(0.11, 2)$ \\
$(0.13, 0.16]$ & $49.2902$ & $170.57$ & $210.940$ & $g(0.16) + 6\Tcal(0.13, 2)$ \\
$(0.16, 0.20]$ & $43.0459$ & $101.88$ & $116.557$ & $g(0.20) + 6\Tcal(0.16, 2)$ \\
$(0.20, 0.25)$ & $37.4906$ & $40.77$ & $46.412$ & $g(0.25) + 6\Tcal(0.20, 2)$ \\
\bottomrule
\end{tabular}
\end{table}

\section{Concluding remarks}\label{sec:remarks}

\textbf{Margins.} The proof has little slack. The tightest estimates are the far field near $r = 4$ in Table~\ref{tab:far} (a margin of $1.0\%$ of $B_1$), the first window cell of Table~\ref{tab:window} ($1.1\%$ of $B_2$) and the interval $[0.25, 0.30]$ in Table~\ref{tab:near} ($2.8\%$ of $B_1$). The cap $c = 0.0162$, the coefficients $0.83$ and $1.06$, the window $[1.96, 2.04]$ and the threshold $0.25$ are parameters that have to fit together.

\textbf{Thirteen points.} The method does not extend directly. For $n$ points the loss identity gives $n c_n$ with $c_n = (2\sqrt3 - \pi) - 2\sqrt3/n$, and the average shortfall per ordered pair must stay below $(P_0 - c_n)/(n - 1)$. For $n = 13$ this budget is about $18.8 \times 10^{-4}$, while the far-field bound of Lemma~\ref{lem:far} tends to $30.18 \times 10^{-4}$ as $r \to \infty$; much sharper estimates, or a different price, would be needed. The gap between twelve points and the 44 points of the smallest known non-coverable configuration remains wide.

\textbf{Formal verification.} The argument rests on many certified numerical inequalities, summarized in Tables~\ref{tab:near} to~\ref{tab:credit}, and on several delicate measure-theoretic identities. Machine checking rules out arithmetic slips in the tables and gaps in the measure theory, both easy to miss in a proof of this length.

\textbf{Provenance.} The Lean formalization \cite{lean4, mathlib}, given in the repository \url{https://github.com/p2perrault/cover12points} and the present text were produced with the assistance of Claude (Anthropic).
% =================================================================== references

\end{document}